\documentclass[11pt,a4paper]{article}
\usepackage[T1]{fontenc}
\usepackage[utf8]{inputenc}
\usepackage{lmodern}
\usepackage[margin=28mm]{geometry}
\usepackage{amsmath,amssymb,mathtools,bm,amsthm,booktabs,enumitem}
\usepackage[authoryear,round]{natbib}
\usepackage{microtype}
\usepackage[hidelinks]{hyperref}
\usepackage{orcidlink}
\newtheorem{theorem}{Theorem}[section]
\newtheorem{lemma}[theorem]{Lemma}
\newcommand{\E}{\mathbb E}\newcommand{\Pp}{\mathbb P}
\newcommand{\R}{\mathbb R}
\newcommand{\ind}{\mathbf 1}
\newcommand{\as}{\xrightarrow{\mathrm{a.s.}}}
\newcommand{\var}{\operatorname{Var}}
\newcommand{\dd}{\,\mathrm d}
\newcommand{\refdoi}[1]{\href{https://doi.org/#1}{doi:\nolinkurl{#1}}}
\newcommand{\fl}[1]{\lfloor #1\rfloor}

\newcommand{\law}{\Rightarrow}
\newcommand{\op}{o_{\Pp}}
\newcommand{\Op}{O_{\Pp}}
\hypersetup{pdftitle={Limit laws and domains of attraction for sums of record values},
 pdfauthor={Martín Alcalde, Raúl Gouet, Miguel Lafuente, F. Javier López and Gerardo Sanz},
 pdfkeywords={record values, domains of attraction, infinite divisibility, Poisson process}}
\title{\vspace{-1.85\baselineskip}Limit laws and domains of attraction\\for sums of record values}
\author{Mart\'in Alcalde\textsuperscript{1,2}\,\orcidlink{0009-0007-4275-2998}\quad
Ra\'ul Gouet\textsuperscript{3}\,\orcidlink{0000-0003-3125-6773}\quad
Miguel Lafuente\textsuperscript{1,2,}\thanks{Corresponding author (\href{mailto:miguellb@unizar.es}{miguellb@unizar.es}).}\hspace{0.53em}\orcidlink{0000-0001-8471-3224}\\[.25em]
F. Javier L\'opez\textsuperscript{1,2}\,\orcidlink{0000-0002-7615-2559}\quad
Gerardo Sanz\textsuperscript{1,2}\,\orcidlink{0000-0002-6474-2252}}
\date{\vspace{-.45em}\footnotesize \textsuperscript{1}Departamento de M\'etodos Estad\'isticos, Facultad de Ciencias, Universidad de Zaragoza, Spain\\
\textsuperscript{2}Instituto de Biocomputaci\'on y F\'isica de Sistemas Complejos (BIFI), Universidad de Zaragoza, Spain\\
\textsuperscript{3}Departamento de Ingenier\'ia Matem\'atica y Centro de Modelamiento Matem\'atico,\\
Universidad de Chile, Beauchef 851, Edificio Norte, 8370456 Santiago, Chile\endgraf}
\begin{document}
\maketitle
\vspace{-2.1\baselineskip}

\begin{abstract}
We establish a limit theorem for sums of record values analogous to the classical extreme value theorem for maxima. For a sequence of independent and identically distributed random variables with an arbitrary continuous distribution function, we give necessary and sufficient conditions for the existence of centring and scaling constants under which the sum of the first $m$ upper record values converges in distribution to a nondegenerate limit. We determine all possible limiting distributions and characterise their domains of attraction, thus answering two open questions in the literature. Up to location and positive scale, the limits are normal, lognormal or infinitely divisible with no Gaussian part and an infinite, diffuse L\'evy measure concentrated on the negative half-line. For each of these limiting laws, we construct a continuous parent distribution in its domain of attraction. In the third case, this distribution is unique up to location and scale. The conditions are expressed in terms of the exponential quantile of the parent distribution and require neither moments nor differentiability.
\end{abstract}



\section{Introduction}\label{sec:intro}

Let $X_1,X_2,\ldots$ be independent and identically distributed (iid) random variables with continuous distribution function (df) $F$. Put $T_1=1$ and $T_{j+1}=\min\{n>T_j:X_n>X_{T_j}\}$, $j\ge1$, and denote by $R_m=X_{T_1}+\cdots+X_{T_m}$ the sum of the first $m$ upper record values.

The Fisher--Tippett--Gnedenko theorem determines the limiting types for maxima of iid observations. As usual, two laws are of the same type if they differ only in location and positive scale. For individual record values, \citet{Resnick} determined the limiting types and characterised their domains of attraction. The corresponding problem for sums of record values was posed by \citet[Section~3]{AV}, who asked for all possible nondegenerate limits in distribution of
\begin{equation}\label{eq:problem}
                    (R_m-c_m)/q_m,\qquad c_m\in\R,\quad q_m>0,
\end{equation}
as $m\to\infty$, and for necessary and sufficient conditions on $F$ for attraction to each of them.

Stable laws of every index \citep{SLW1} and other infinitely divisible laws \citep{BGSS} are known to occur as limits in \eqref{eq:problem}. To our knowledge, however, the problem of determining all possible limiting types has remained open. Even in the normal case, the known characterisations of the domain of attraction apply to particular classes of $F$.

\hyperref[th:full]{Our main result} answers both questions for an arbitrary continuous $F$. We denote the right endpoint of the support of $F$ by $b=\sup\{y:F(y)<1\}$. If $b=\infty$, the normal and lognormal types exhaust the possibilities.

When $b<\infty$, we obtain, in addition to the normal law, a class of infinitely divisible laws with negative jumps. In this class the limiting law determines the entire df $F$ up to location and scale. To illustrate this fact, in Section~\ref{sec:gap} we couple two samples whose maxima and individual record values eventually coincide almost surely, although the limits of their record sums are of different types.

To describe the domains of attraction, let $w$ be the exponential quantile of $F$, given by $w(x)=F^{-1}(1-e^{-x})$, $x>0$, where $F^{-1}(p)=\inf\{y:F(y)\ge p\}$, $0<p<1$. In the usual Poisson representation, we have $X_{T_j}=w(\Gamma_j)$, where the $\Gamma_j$ are the successive arrival times of a Poisson process of rate one. To avoid any moment assumption on the left tail of $F$, put $u(x)=w(x\vee1)$ and, for $x>0$, let
\begin{equation}\label{eq:scales}
 L(x)=\int_0^x u(y)\dd y,\qquad
 a^2(x)=\int_0^x\{u(x)-u(y)\}^2\dd y .
\end{equation}
Thus $L(x)$ is the expected sum of the $u(\Gamma_j)$ up to time $x$, and $a(x)$ is the standard deviation of the corresponding sum of differences $\sum_{\Gamma_j\le x}\{u(x)-u(\Gamma_j)\}$.

Since $a$ is nondecreasing, we distinguish two cases. Suppose first that $a(x)\to\infty$. If \eqref{eq:problem} converges to a nondegenerate law for some choice of $c_m$ and $q_m$, we show that there exists $\theta\ge0$ such that $a(x+t\sqrt x)/a(x)\to e^{\theta t}$ as $x\to\infty$, for every $t\in\R$. This condition is also sufficient and characterises attraction to the normal law for $\theta=0$ and to the law of $\exp(\theta G)$ for $\theta>0$, where $G$ is standard normal.

The other possibility is that $a$ is bounded. This occurs if and only if the right endpoint $b$ of $F$ is finite and $h(x)=b-w(x)$ satisfies $\int_1^\infty h(x)^2\dd x<\infty$. In this case we obtain the infinitely divisible laws with negative jumps mentioned above.

As regards the normal domain of attraction, sufficient conditions were given by \citet{BGSS}, \citet{SSW} and \citet{VA}. In particular, \citet[Theorem~2.1]{SSW} assume $w$ continuous and nonnegative, whereas our criterion allows for jumps. Bose et al.~\citeyearpar{BGS} deduce asymptotic normality of the sums from that of individual records under additional regular variation assumptions.

For certain lognormal-type and regularly varying tails, \citet{HSW} and \citet{SH}, respectively, proved asymptotic normality of $\log R_m$ and ruled out nondegenerate limits in \eqref{eq:problem}. For $w(x)=\exp(cx^\beta)$, $c>0$, Theorems~2.1 and~3.2 of \citet{HSW} cover $0<\beta<1/2$ and $1/2<\beta<1$, respectively. At the boundary $\beta=1/2$, we obtain a limit of lognormal type for $R_m$ itself after centring and scaling.

When the right endpoint $b$ is finite, the deficit $b-X_{T_j}$ of the $j$th record can be written as $h(\Gamma_j)$. If these deficits are summable, the relation between $F$ and the L\'evy measure of their sum follows from the results of \citet{BGSS,lower}. Su, Lou and Wei \citeyearpar{SLW1,SLW2} obtained normal and stable limits and, under additional assumptions, characterised asymptotic normality when $h$ is regularly varying with index $-1/2$.

When $\int_1^\infty h(x)^2\dd x<\infty$, \citet[Theorem~4.1]{SSH} obtained convergence in distribution after compensation for sums of functions of Poisson arrival times and gave a converse construction starting from a L\'evy measure. The jumps in their formula (14) have the opposite sign since they consider the sum of the deficits. In our setting $w$ is strictly increasing by continuity of $F$, so that the L\'evy measure is necessarily diffuse. The series representation of \citet[Theorem~4.1]{Rosinski} yields almost sure convergence in this case. We show that every diffuse L\'evy measure of infinite mass concentrated on $(-\infty,0)$ arises in this way and determine the domain of attraction of each limiting law in this class.

Conditionally on $\Gamma_{m+1}=x$, the first $m$ arrivals are uniform order statistics on $(0,x)$ \citep[(1.4)]{SSW}. This relates $R_m$ to trimmed and extreme sums \citep{GP,CHM}. For bounds on conditional means of $R_m$ under moment assumptions, see \citet{RS}. Here we deduce restrictions on $F$ from unconditional convergence in \eqref{eq:problem}, with the limit and normalisation unspecified.

Suppose now that $a(x)\to\infty$ and that \eqref{eq:problem} has a nondegenerate limit. Since $\Gamma_m$ fluctuates about $m$ on the scale $\sqrt m$, we compare $R_m$ with $R_{\fl{m+t\sqrt m}}$, $t\in\R$. From any subsequence we can select a further one along which, for each fixed $t$, the latter sum, suitably centred and scaled, converges in distribution to $\sigma Z+f(G+t)$. Here $\sigma\ge0$, $Z$ is standard normal and independent of $G$, and $f$ is convex and nondecreasing with $f(0)=0$. The term $\sigma Z$ describes the fluctuation in the sum up to time $m$ after allowing for the number of arrivals, and $f(G+t)$ the adjustment needed to reach the prescribed rank.

The point is that $\sigma$ and $f$ are the same for all $t$. Since \eqref{eq:problem} converges along the whole sequence, the law of $\sigma Z+f(G+t)$ must be of the same type for every $t$. This restriction on the translates of $f$ implies that either $f$ is linear or $f(t)=c(e^{\theta t}-1)$ with $c,\theta>0$ and $\sigma=0$. These two cases yield the condition on $a$ with $\theta=0$ and $\theta>0$, respectively.

The rest of the paper is organised as follows. In Section~\ref{sec:main} we state the main result and discuss the role of the upper tail. Section~\ref{sec:examples} contains examples. The proof is given in Section~\ref{sec:proof}.

\section{Limit laws and domains of attraction}\label{sec:main}

By continuity of $F$, $F(w(x))=1-e^{-x}$ for $x>0$. Hence $w$ is strictly increasing, even if $F$ has intervals of constancy. The truncation in \eqref{eq:scales} applies only to the normalising constants. The records and their deficits are computed with $w$. For $m\ge2$, integration over $(0,1)$ in \eqref{eq:scales} gives $a^2(m)\ge\{w(m)-w(1)\}^2>0$.

We say that $R_m$ admits a limit if \eqref{eq:problem} converges in distribution to a finite nonconstant random variable for some choice of $c_m$ and $q_m$. The domain of attraction of a given law consists of all $F$ yielding that limit. We write $\law$ for convergence in distribution and $\as$ for almost sure convergence.

Let $G$ be standard normal with df $\Phi$. Write $H_0(t)=t$ and $H_\theta(t)=(e^{\theta t}-1)/\theta$ for $\theta>0$. For $\theta\ge0$ consider the condition
\begin{equation}\label{eq:clocka}
 \lim_{x\to\infty}\frac{a(x+t\sqrt x)}{a(x)}=e^{\theta t},\qquad t\in\R .
\end{equation}

\begin{theorem}\label{th:full}
Let $F$ be any continuous df on $\R$. The sums $R_m$ admit a limit if and only if one of the following three mutually exclusive conditions holds.
\begin{enumerate}[label=(\roman*),ref=\roman*]
\item \textup{Normal limits.} $a(x)\to\infty$ and \eqref{eq:clocka} holds with $\theta=0$. Then $(R_m-L(m))/a(m)\law G$.
\item \textup{Lognormal limits.} $a(x)\to\infty$ and \eqref{eq:clocka} holds for some $\theta>0$. Equivalently, $b=\infty$ and \eqref{eq:clocka} holds with $w$ in place of $a$. Then $(R_m-L(m))/a(m)\law H_\theta(G)$.
\item \textup{Infinitely divisible limits with negative jumps.} $b<\infty$ and $h=b-w$ satisfies $\int_1^\infty h^2<\infty$. Then
\begin{align}
 R_m-mb+\int_1^m h(y)\dd y &\ \as\ Y,\label{eq:finite}\\
 \E e^{itY}&=\exp\left\{\int_0^\infty
 (e^{-ith(y)}-1+ith(y)\ind_{\{y>1\}})\dd y\right\}.\notag
\end{align}
As $F$ varies, the laws in this case are, up to location, precisely the infinitely divisible laws with no Gaussian part and an infinite, diffuse L\'evy measure concentrated on $(-\infty,0)$.
For a law in this class with L\'evy measure $\nu$, the domain of attraction consists precisely of the df's $F$ with $b<\infty$ satisfying, for some $s>0$,
\[
 F(b-st)=1-\exp\{-\nu((-\infty,-t))\},\qquad t>0 .
\]
\end{enumerate}
\noindent In each case, the nondegenerate limits of \eqref{eq:problem} are precisely the laws of the indicated type.
\end{theorem}

The function $a$ is nondecreasing and, by monotone convergence,
\begin{equation}\label{eq:split}
                    a^2(\infty):=\lim_{x\to\infty}a^2(x)=\int_0^\infty(b-u(y))^2\dd y ,
\end{equation}
with the value infinity for $b=\infty$. Thus boundedness of $a$ is equivalent to the condition in (iii). If $a$ diverges, the question of convergence reduces to deciding whether \eqref{eq:clocka} holds for some $\theta\ge0$.

In case (ii), no common scale can yield nondegenerate limits for the sums at two distinct positive times. Put $m_n(r)=\fl{nr}$, $r>0$, and fix $0<s<t$. Suppose that, along a common subsequence, both $(R_{m_n(s)}-c_n)/q_n$ and $(R_{m_n(t)}-d_n)/q_n$ converge to nondegenerate laws, where $c_n,d_n\in\R$ and $q_n>0$. For each $K>0$, $m_n(t)\ge m_n(s)+K\sqrt{m_n(s)}$ eventually. Thus, by monotonicity of $a$ and \eqref{eq:clocka},
\[
 \frac{a(m_n(t))}{a(m_n(s))}\ge
 \frac{a\bigl(m_n(s)+K\sqrt{m_n(s)}\bigr)}{a(m_n(s))}\longrightarrow e^{\theta K}.
\]
Since $K$ is arbitrary, $a(m_n(s))/a(m_n(t))\to0$. On the other hand, by (ii) and the convergence of types theorem, $a(m_n(r))/q_n$ would have a finite positive limit along the same subsequence for both $r=s$ and $r=t$, a contradiction.
Immediately after \href{https://doi.org/10.1080/02331888.2012.719515}{Theorem~2(iii)}, \citet[p.~133]{BG14} noted this difficulty for the partial sum process of ordinary records. \citet[p.~45]{BGS} observed a similar separation of scales for individual records.

To see why only the upper tail of $F$ matters in (i) and (ii), consider two df's whose exponential quantiles agree on $[K,\infty)$ for some $K>1$. Denote the corresponding functions in \eqref{eq:scales} by $u_i,a_i$, $i=1,2$. By the triangle inequality in $L^2(0,x)$,
\[
           |a_1(x)-a_2(x)|\le\left\{\int_0^K(u_1(y)-u_2(y))^2\dd y\right\}^{1/2},
           \qquad x>K .
\]
Thus, if either scale tends to infinity, so does the other and they are asymptotically equivalent. On the other hand, if $a(\infty)<\infty$, the L\'evy measure $\nu_F$ of $Y$ satisfies
\begin{equation}\label{eq:tail}
              \nu_F((-\infty,-t))=-\log(1-F(b-t)),\qquad t>0 .
\end{equation}
Consequently, a prescribed limiting law in (iii) determines the values of $F$ at every distance from its right endpoint, once the origin and the unit of measurement have been fixed.

\section{Examples}\label{sec:examples}

We first illustrate the three cases of our main result and give examples in which no choice of $c_m$ and $q_m$ yields a nondegenerate limit in \eqref{eq:problem}. In the last example we start from a given limit law and determine its domain of attraction.

\subsection{An infinite right endpoint}

Let $E$ be a standard exponential random variable and take $F$ to be the df of $\exp(cE^\beta)$, with $c,\beta>0$. Thus $w(x)=\exp(cx^\beta)$. For $0<r<1$ and $x>1/r$, it follows from \eqref{eq:scales} that
\[
 \sqrt r\,\left(1-\frac{w(rx)}{w(x)}\right)
 \le \frac{a(x)}{\sqrt x\,w(x)}\le1 .
\]
Since $w(rx)/w(x)\to0$, letting first $x\to\infty$ and then $r\uparrow1$, we obtain $a(x)\sim\sqrt x\,w(x)$. On the other hand, for each fixed $t$,
\[
 \log\frac{w(x+t\sqrt x)}{w(x)}
      =c x^{\beta-1/2}\{\beta t+o(1)\}.
\]
It follows from \hyperref[th:full]{parts (i) and (ii) of our main result} that
\[
 \frac{R_m-L(m)}{a(m)}\law
 \begin{cases}
     G,&0<\beta<1/2,\\
     H_{c/2}(G),&\beta=1/2.
 \end{cases}
\]
In particular, every lognormal type occurs. For $\beta>1/2$, however, $a(x+\sqrt x)/a(x)\to\infty$. Hence no choice of centring and scaling constants gives a nondegenerate limit. This includes the Pareto distribution, obtained for $\beta=1$, with $1-F(y)=y^{-1/c}$, $y\ge1$.

For the cases $0<\beta<1/2$ and $1/2<\beta<1$, see also Theorems~2.1 and~3.2 of \citet{HSW}, respectively. The impossibility of convergence in \eqref{eq:problem} for Pareto observations follows also from Proposition~3.1 of \citet{SH}. In the latter case Su and Hu obtain a normal limit after taking logarithms of the sums. For related results on logarithms of weighted sums of transformed arrival times, see \citet{BG10}.

\subsection{A finite right endpoint}

Consider now the df of $b-E^{-\gamma}$, where $E$ is again standard exponential, $b\in\R$ and $\gamma>0$. This example was studied, for $b=1$, by Su, Lou and Wei \citeyearpar[Theorem~2.1]{SLW1}. Here
\[
       w(x)=b-x^{-\gamma},\qquad F(b-t)=1-e^{-t^{-1/\gamma}},\quad t>0 .
\]
Since $h(x)=x^{-\gamma}$, the integral in (iii) is finite if and only if $\gamma>1/2$. For the remaining values of $\gamma$, we have, for $x\ge1$,
\[
 a^2(x)=(1-x^{-\gamma})^2+\int_1^x(y^{-\gamma}-x^{-\gamma})^2\dd y .
\]
On integrating we obtain
\[
 a^2(x)\sim\frac{2\gamma^2 x^{1-2\gamma}}{(1-\gamma)(1-2\gamma)}
 \quad(0<\gamma<1/2),\qquad
 a^2(x)=\log x-2+2x^{-1/2}\quad(\gamma=1/2).
\]
In both cases \eqref{eq:clocka} holds with $\theta=0$ and the limit is normal. In particular the scale is of order $\sqrt{\log m}$ at the boundary.

For $\gamma>1/2$, \eqref{eq:tail} gives $\nu_F((-\infty,-t))=t^{-\alpha}$, $t>0$, where $\alpha=1/\gamma$. Thus $Y$ in \eqref{eq:finite} has a stable law of index $\alpha$ with negative jumps. Indeed, for independent copies $Y_1,Y_2$ of $Y$ and $r,s>0$, the L\'evy measures of $rY_1+sY_2$ and $(r^\alpha+s^\alpha)^{1/\alpha}Y$ have the same tail $(r^\alpha+s^\alpha)t^{-\alpha}$. Both laws have zero Gaussian part and hence differ at most by a translation.

\subsection{Determining the parent distribution}\label{sec:gap}

Consider a law as in \hyperref[th:full]{part (iii) of our main result} with L\'evy measure $\nu$ given by
\[
                \nu((-\infty,-t))=\max\{0,-\log t\},\qquad t>0 .
\]
By (iii), $F$ belongs to its domain of attraction if and only if its right endpoint $b$ is finite and, for some $s>0$,
\[
 F(b-st)=\begin{cases}1-t,&0<t<1,\\0,&t\ge1.\end{cases}
\]
Thus the domain consists precisely of the uniform distributions on bounded nondegenerate intervals. Conversely, for the uniform distribution on $(0,1)$, $h(x)=e^{-x}$ and \eqref{eq:tail} yields the above measure. For the corresponding calculation with positive deficits from the upper endpoint see also \citet[Example~5.1]{SSH}. Sums of lower records from a uniform distribution were studied by \citet{NS}.

To illustrate this characterisation, let $U_1,U_2,\ldots$ be iid uniform random variables on $(0,1)$ and put $V_i=U_i/2$ if $U_i<1/2$ and $V_i=U_i$ otherwise. Since the transformation is strictly increasing, the two sequences have the same record times. From the first observation exceeding $1/2$ onwards, their maxima and record values coincide almost surely. Thus the difference between the two sums of record values is eventually a random constant.

The two continuous df's agree on $[1/2,1]$. Since $1-e^{-1}>1/2$, both exponential quantiles equal $1-e^{-x}$ for $x\ge1$. It follows that \eqref{eq:finite} holds for both sums with the same centring constants $c_m=m-e^{-1}+e^{-m}$. By the preceding characterisation the limits are of different types, since the df of $V_i$ is constant at $1/2$ throughout $[1/4,1/2]$.

\section{Proof of the main result}\label{sec:proof}

When $a(x)\to\infty$ we use the Poisson representation first to bound the normalising constants and then to compare sums at neighbouring ranks. We deal with bounded $a$ separately. We write $\op(1)$ and $\Op(1)$ for quantities tending to zero in probability and bounded in probability, respectively. In deterministic bounds, the subscript in $O_K$ indicates dependence on $K$.

\subsection{The Poisson representation}

Let $E_i$ be iid standard exponentials and take $X_i=w(E_i)$. Since $1-e^{-E_i}$ is uniform on $(0,1)$, the $X_i$ have df $F$ and, by strict increase of $w$, both sequences have the same record times. Given the observations up to an exponential record of height $y$, the first subsequent observation above $y$ has the law of $E_1$ conditional on $E_1>y$. Indeed, summing over the possible waiting times gives the geometric series with ratio $1-e^{-y}$. The excess is standard exponential independently of the past. Thus the exponential record heights $\Gamma_j$ are the successive arrival times of a Poisson process $N$ of rate one, and
\begin{equation}\label{eq:rep}
             R_m=\sum_{j=1}^m w(\Gamma_j)=\int_{(0,\Gamma_m]} w\,\dd N.
\end{equation}
All integrals against $N$ include the upper endpoint and exclude the lower one. Since this construction gives the joint law of the whole sequence of record values, we can use it for the almost sure convergence in (iii) as well.

We write $\widetilde N(\dd y)=N(\dd y)-\dd y$. For bounded measurable $v$ on a bounded interval, the characteristic function of the compensated Poisson integral is
\begin{equation}\label{eq:poisson}
 \E\exp\left(it\int v\,\dd\widetilde N\right)
 =\exp\left\{\int(e^{itv}-1-itv)\dd y\right\}.
\end{equation}
For the uncompensated integral we omit $-itv$ and may take any real measurable $v$ on that interval. For a sequence of integrands $v_n$ with $\sup|v_n|\to0$ and $\int v_n^2$ tending to a finite limit, Taylor's formula in \eqref{eq:poisson} gives convergence of the compensated integrals to a centred normal with this limiting variance. We shall also use this argument for linear combinations.

\subsection{A bound on the normalising constants}

Throughout this subsection and the next two we assume that $a(x)\to\infty$. We first consider a nonnegative $w$ and use $w$ in place of $u$ in \eqref{eq:scales}. We explain below how to return to the general case. We have $w(x)=o(a(x))$, since $a(x)\ge\sqrt K(w(x)-w(K))$ for fixed $K>0$ and $x>K$. Also, for $0<x<y$,
\begin{equation}\label{eq:triangle}
 x(w(y)-w(x))^2\le a(y)^2-a(x)^2,\qquad
 a(y)-a(x)\le\sqrt y(w(y)-w(x)).
\end{equation}
The first inequality follows by expanding the square on $(0,x)$ and the second by applying the triangle inequality after extending $w(x)-w$ by zero to $(x,y)$.

\begin{lemma}\label{le:tight}
Let $w\ge0$ and $a(x)\to\infty$. Suppose $(R_m-c_m)/q_m$ is tight along a sequence tending to infinity, where $q_m>0$. Then, on this sequence, $q_m\to\infty$, $|c_m-L(m)|=O(q_m)$ and for every fixed $K$,
\begin{equation}\label{eq:tighta}
                         a(m+K\sqrt m)=O_K(q_m).
\end{equation}
\end{lemma}
\begin{proof}
To bound the normalising constants we compare $R_m$ with a sum over a fixed interval, allowing for the difference between $m$ and the number of arrivals in that interval. For a fixed level $r>0$, let
\[
 Q_m(r)=\int_0^r w\,\dd N+w(r)(m-N(r)).
\]
In making up the difference between $N(r)$ and $m$ we either add records above $w(r)$ or remove records at most equal to $w(r)$. Hence
\begin{equation}\label{eq:remainder}
 0\le R_m-Q_m(r)\le |N(r)-m|\,|w(\Gamma_m)-w(r)|.
\end{equation}
Take $r=m+K\sqrt m$. The identity
\[
 Q_m(r)-\E Q_m(r)=\int_0^r(w(y)-w(r))\,\dd\widetilde N(y)
\]
explains the choice of $a$ in \eqref{eq:scales}. The variance of this integral is $a^2(r)$ and, after division by $a(r)$, its integrand is bounded in absolute value by $w(r)/a(r)\to0$. Hence $(Q_m(r)-\E Q_m(r))/a(r)\law G$ by \eqref{eq:poisson}. If $a(r)/q_m\to\infty$ on a subsequence, tightness forces $(c_m-\E Q_m(r))/a(r)\to+\infty$ by the unbounded right tail of the normal. But for $s=r-\sqrt m$, the event $N(s)<m\le N(r)$ has limiting probability $\Phi(K)-\Phi(K-1)>0$. On this event
\[
 R_m\le Q_m(r)+(w(r)-w(s))(N(r)-m).
\]
Here $N(r)-m=\Op(\sqrt m)$ and $\sqrt s(w(r)-w(s))\le a(r)$. Thus, conditionally on $N(s)<m\le N(r)$, we have $(R_m-\E Q_m(r))/a(r)=\Op(1)$ and hence $(R_m-c_m)/q_m\to-\infty$ in probability. Since the probability of the conditioning event stays bounded away from zero, this contradicts tightness and proves \eqref{eq:tighta}.

Taking $K=0$ gives $q_m\to\infty$ since $a(m)\to\infty$. Take $r=m$ in \eqref{eq:remainder}. We have $\E Q_m(m)=L(m)$ and $\var Q_m(m)=a(m)^2$. For fixed $K>0$, on $|\Gamma_m-m|\le K\sqrt m$, \eqref{eq:triangle} and \eqref{eq:tighta} give $|w(\Gamma_m)-w(m)|=O_K(q_m/\sqrt m)$. Tightness of $(\Gamma_m-m)/\sqrt m$ now gives $R_m-L(m)=\Op(q_m)$, proving the bound on $c_m$.
\end{proof}

For a general continuous df and $a$ as in \eqref{eq:scales} tending to infinity, use the strictly increasing positive function $v(x)=u(x)-u(1)+(x\wedge1)$, $x>0$. For $g=u,v$, write $L_g$ and $a_g$ for the functions in \eqref{eq:scales} with $u$ replaced by $g$. Then for $x\ge1$ we have
\[
 a_u(x)\le a_v(x)\le a_u(x)+1,\qquad
 L_v(x)-L_u(x)=x(1-u(1))-1/2.
\]
Indeed, for $0<y\le x$ the increments $v(x)-v(y)$ and $u(x)-u(y)$ differ by $(1-y)\ind_{(0,1)}(y)$. Moreover, writing $R_m^v=\sum_{j\le m}v(\Gamma_j)$, we have
\[
 R_m-L_u(m)-(R_m^v-L_v(m))
  =\sum_{j\le m:\,\Gamma_j\le1}\{w(\Gamma_j)-u(1)+1-\Gamma_j\}-1/2 .
\]
The right hand side is eventually constant almost surely, since $N(1)$ is finite. If the original normalised sums were tight on a subsequence of bounded scales, then $R_m^v$ centred at $c_m+L_v(m)-L_u(m)$ would be tight at scale one, contrary to Lemma~\ref{le:tight}. Thus $q_m\to\infty$, the eventual constant is negligible and the lemma holds with \eqref{eq:scales}. In the arguments for $a(x)\to\infty$ we can therefore work with a nonnegative $w$ and omit the cut at one, returning to \eqref{eq:scales} in the conclusions.

\subsection{Sums at neighbouring ranks}

Put $\mu(x)=L(x)/x$, $d(x)=w(x)-\mu(x)$ and
\begin{equation}\label{eq:variance}
       V(x)=\int_0^x(w(y)-\mu(x))^2\dd y,\qquad a^2(x)=V(x)+xd(x)^2 .
\end{equation}
Let $G$ and $Z$ be independent standard normal variables. In the following lemma, which will be applied with $k=\fl{m+t\sqrt m}$, we distinguish two contributions to the limit. The term in $Z$ comes from the sum up to a fixed level, after removing the part explained by the number of records up to that level, while $G$ accounts for the fluctuation in the last arrival time. For related representations in the study of trimmed and extreme sums, see \citet{GP,CHM}. Here the dependence of the limit on $t$ will allow us to identify its type.

\begin{lemma}\label{le:local}
Let $w\ge0$, $a(x)\to\infty$ and $q_m>0$. Suppose \eqref{eq:tighta} holds for each $K>0$ along a sequence tending to infinity. Write $x_m(t)=m+t\sqrt m$ and, for $x_m(t)>0$, put
\[
 D_m(t)=\frac{\sqrt m}{q_m}\{w(x_m(t))-\mu(m)\},\qquad
 f_m(t)=\int_0^tD_m(u)\dd u .
\]
There is a subsequence along which $\sqrt{V(m)}/q_m\to\sigma\ge0$ and $D_m$ converges at continuity points to a nonnegative nondecreasing function $D$ on $\R$. On any such subsequence, with $f(t)=\int_0^tD(u)\dd u$ and for any sequence of integers $k=k(m)$ such that $(k-m)/\sqrt m\to t\in\R$, we have
\begin{equation}\label{eq:neighbours}
 \frac{R_k-L(m)-\mu(m)(k-m)}{q_m}
             \law \sigma Z+f(G+t).
\end{equation}
\end{lemma}
\begin{proof}
On each compact interval the nondecreasing $D_m$ are uniformly bounded for large $m$, since \eqref{eq:variance} bounds their values at zero and \eqref{eq:triangle} bounds their oscillation. For $-K\le t\le0$, putting $x=x_m(t)$, we have
\[
 (\mu(m)-w(x))_+\le \frac{m-x}{m}(w(m)-w(x))=O_K(q_m/m).
\]
This shows that any pointwise limit is nonnegative. Taking limits first at rational points and using monotonicity gives the required selection. By bounded convergence on compact intervals and the local bounds on $D_m$, $f_m$ converges locally uniformly to the convex nondecreasing function $f$.

Let $J_m(x)=\int_0^x(w-\mu(m))\dd\widetilde N$. By \eqref{eq:poisson},
\[
 \left(\frac{J_m(m)}{q_m},\frac{m-N(m)}{\sqrt m}\right)
 \law(\sigma Z,G).
\]
The mixed term in the integrated square vanishes since $\int_0^m(w(y)-\mu(m))\dd y=0$, and $w(m)=o(a(m))=o(q_m)$. Put $B_m=(m-N(m))/\sqrt m$ and $t_k=(k-m)/\sqrt m$. For each fixed $K>0$, uniformly in integers $k$ with $|t_k|\le K$,
\begin{equation}\label{eq:pathapprox}
 \frac{R_k-L(m)-\mu(m)(k-m)}{q_m}
           =\frac{J_m(m)}{q_m}+f(B_m+t_k)+\op(1).
\end{equation}
To see this, write $v=(w-\mu(m))/q_m$. Its absolute value is bounded by $C_A/\sqrt m$ on $[x_m(-A),x_m(A)]$ for each fixed $A>0$. At any fixed $s$ in $[-A,A]$,
\[
 \frac{N(x_m(s))-N(m)}{\sqrt m}=s+\op(1),\qquad
 \int_{(0,x_m(s)]}v\,\dd N
     =\frac{J_m(m)}{q_m}+f_m(s)+\op(1).
\]
Indeed, in both centred increments the integral of the squared integrand is $O_A(1/\sqrt m)$, so \eqref{eq:poisson} applies. These relations hold simultaneously on a finite grid of mesh at most $\eta<1/2$ containing the endpoints. For $A>K+1$, on $|B_m|\le A-K-1$ choose a grid point $s$ within $\eta$ of $B_m+t_k$. On this event, apart from a set of probability tending to zero, all the ranks in question lie between the counts at the endpoints. Moreover,
\[
 \frac{|N(x_m(s))-k|}{\sqrt m}
     \le |s-B_m-t_k|+\op(1)\le\eta+\op(1).
\]
Each term added or removed in replacing $N(x_m(s))$ by $k$ is bounded in absolute value by $C_A/\sqrt m$. Hence the error is at most $C_A(\eta+\op(1))$, uniformly in those ranks. The resulting sum is the left hand side of \eqref{eq:pathapprox}. Use local uniform convergence of $f_m$ and uniform continuity of $f$ on $[-A,A]$, let $\eta\downarrow0$ and then $A\to\infty$. This proves \eqref{eq:pathapprox} by tightness of $B_m$. Since $t_k\to t$, the joint normal limit and continuity of $f$ give \eqref{eq:neighbours}.
\end{proof}

\subsection{Normal and lognormal limits}\label{sec:wholeproof}

We recall two elementary facts concerning convergence of types and monotone transformations. If two increasing affine normalisations of the same sequence give nonconstant limits, the relative scales and centres converge and the limits are of the same type. This follows by comparing quantiles at two common continuity points of the limiting quantile functions with distinct values for each function. Also, two continuous nondecreasing functions which give the same distribution when applied to $G$ agree everywhere. Indeed, a strict inequality at a point would give different probabilities at any level strictly between the two values, by continuity and the positive normal density.

\begin{proof}[Proof of parts (i) and (ii)]
We first prove the necessity of \eqref{eq:clocka}. The main observation is that the limits obtained in Lemma~\ref{le:local} must now be of the same type for every $t$.

Suppose $a(x)\to\infty$ and $(R_m-c_m)/q_m$ converges in law to a finite nonconstant random variable. Take $k=\fl{m+t\sqrt m}$ in Lemma~\ref{le:local} for each real $t$. By Lemma~\ref{le:tight}, from any subsequence we can select a further one as in \eqref{eq:neighbours}, with $(c_m-L(m))/q_m$ convergent. On this same subsequence, \eqref{eq:neighbours} holds for every fixed $t$, with the same $\sigma$ and $f$. The limit is nonconstant at $t=0$ and hence at every $t$, since $G+t$ and $G$ have equivalent laws. Now $(R_k-c_k)/q_k$ has the same limit in distribution as $(R_m-c_m)/q_m$. Comparing the two normalisations of $R_k$ and applying convergence of types, we obtain constants $A(t)>0$ and $B(t)$ such that
\[
 \sigma Z+f(G+t)\ \stackrel{\rm d}{=}\ A(t)(\sigma Z+f(G))+B(t).
\]

The laws on the left are stochastically ordered in $t$. If $\sigma>0$ they have support $\R$, and therefore $A(t)=1$. Indeed, otherwise the difference between the quantile functions at $t$ and at zero would change sign. Cancelling the Gaussian characteristic function in this case, and directly when $\sigma=0$, we obtain, by continuity and monotonicity of $f$,
\[
 f(x+t)=A(t)f(x)+f(t),\qquad x,t\in\R .
\]
Here we have used $f(0)=0$ to identify $B(t)$ with $f(t)$. If $f$ is nonconstant, evaluating at a point $x$ with $f(x)\ne0$ gives continuity of $A$. Evaluating $f(x+t+u)$ in two ways then gives $A(t+u)=A(t)A(u)$. Hence $A(t)=e^{\theta t}$. For $\theta=0$ the continuous additive function is linear and we obtain $f(x)=cx$, $c\ge0$, where we include $f=0$ by taking $\theta=c=0$. Otherwise, interchanging $t$ and $x$ gives $f(x)=cH_\theta(x)$ with $c>0$ and $\theta>0$ by monotonicity and convexity. In the latter case $\sigma=0$.

In either case $\sigma Z+f(G)$ has the type of $H_\theta(G)$. It remains to express this restriction in terms of $F$. Along this subsequence $D_m(t)\to f'(t)$ for every $t$, by bounding $D_m(t)$ between the left and right difference quotients of $f_m$. For $x=x_m(t)$, replacing $x$ by $m$ in the upper limit of the integral defining $a^2(x)$ gives $V(m)+m(w(x)-\mu(m))^2$. The error is at most $|x-m|(w(x)-w(m))^2$ by monotonicity. Hence
\[
 \left|\frac{a^2(x)}{q_m^2}-\frac{V(m)}{q_m^2}-D_m(t)^2\right|
       \le \frac{|t|}{\sqrt m}(D_m(t)-D_m(0))^2\longrightarrow0 .
\]
Thus $a^2(x_m(t))/q_m^2\to \sigma^2+f'(t)^2=(\sigma^2+c^2)e^{2\theta t}$, with $\sigma^2+c^2>0$. The limiting type identifies $\theta$. Indeed, if $H_\theta(G)$ and $H_\eta(G)$ have the same type, the two continuous increasing functions agree up to location and scale. The ratios of their derivatives at 1 and 0 are then equal, giving $e^\theta=e^\eta$. Dividing the limit for $a^2(x_m(t))/q_m^2$ by that for $t=0$ gives \eqref{eq:clocka} on the selected subsequence. As $\theta$ is independent of the extraction, this proves \eqref{eq:clocka} along all integers. Monotonicity of $a$ and continuity of the limit extend it to real $x$ by bracketing the arguments about $\fl x$ with steps $t\pm\epsilon$ and $\pm\epsilon$.

For the converse, suppose that \eqref{eq:clocka} holds and take $q_m=a(m)$ for all sufficiently large $m$. Then \eqref{eq:tighta} holds for every $K$ and Lemma~\ref{le:local} applies along a further subsequence of any given subsequence. For $\theta=0$, \eqref{eq:triangle} gives vanishing oscillation of $D_m$ on compacts. Consequently $D$ is constant, say $c$, and \eqref{eq:variance} gives $\sigma^2+c^2=1$. Every extracted limit at $t=0$ is therefore standard normal.

For $\theta>0$ put $Q(x)=\sqrt x\,w(x)/a(x)$. For $0<u<x$, the bound $a^2(x)\le xw(x)^2$ and the first inequality in \eqref{eq:triangle} give
\[
 1\le Q(x)\le\sqrt{x/u}\big(1+Q(u)a(u)/a(x)\big).
\]
Take $u=x-K\sqrt x$ with $K$ so large that $e^{-\theta K}<1/2$. By \eqref{eq:clocka} we can choose $x_0>4K^2$ such that
\[
 Q(x)\le 2+\tfrac12 Q(x-K\sqrt x),\qquad x\ge x_0 .
\]
Iteration ends in $[x_0-K\sqrt{x_0},x_0]$, where $Q$ is bounded, so $Q(x)=O(1)$. Returning to the original inequality with this bound, say $C$, we now have $\limsup_{x\to\infty}Q(x)\le1+C e^{-\theta K}$ for every fixed $K>0$. Letting $K\to\infty$ gives $Q(x)\to1$. Hence \eqref{eq:clocka} holds with $w$ in place of $a$. Conversely this last condition implies $\mu(x)=o(w(x))$ since
$\mu(x)/w(x)\le w(x-K\sqrt x)/w(x)+K/\sqrt x$. Thus $\sqrt x\,d(x)\le a(x)\le\sqrt x\,w(x)$ gives $Q(x)\to1$ and \eqref{eq:clocka}. Since $V(m)\le w(m)L(m)$, we obtain $\sigma=0$, $D_m(t)\to e^{\theta t}$, proving the asserted limit in \eqref{eq:neighbours} at $t=0$.

This proves sufficiency since in each case the law obtained is independent of the subsequence. To return to the original df we use the estimates following Lemma~\ref{le:tight}. The assertion about positive $\theta$ follows since $w(x+t\sqrt x)/w(x)\to e^{\theta t}$ for the modified positive function forces it to be unbounded, in which case a constant shift is immaterial.
\end{proof}

\subsection{Infinitely divisible limits with negative jumps}

\begin{proof}[Proof of part (iii)]

Suppose $a(\infty)<\infty$ and recall that $h=b-w$. From \eqref{eq:rep} we have $R_m-mb=-\sum_{j=1}^m h(\Gamma_j)$. Since $h$ is positive and decreasing, with $\int_0^\infty(1\wedge h(y)^2)\dd y<\infty$, we can apply \citet[Theorem~4.1]{Rosinski} with $H(r,v)=-h(r)$. It follows that
\[
 R_m-mb+\int_0^m h(y)\ind_{\{h(y)\le1\}}\dd y
\]
converges almost surely to a random variable whose characteristic function is given by \eqref{eq:finite} with $\ind_{\{h(y)\le1\}}$ in place of $\ind_{\{y>1\}}$. To obtain the centring in \eqref{eq:finite} it suffices, for all sufficiently large $m$, to add the constant
\[
 C=\int_0^\infty h(y)\big(\ind_{\{y>1\}}-\ind_{\{h(y)\le1\}}\big)\dd y .
\]
Indeed, the integrand is bounded in absolute value by one on $(0,1]$ and by $h(1)$ on $(1,\infty)$, where it eventually vanishes. Adding $itC$ to the exponent gives \eqref{eq:finite}. There is no Gaussian part and the L\'evy measure $\nu_F$ is the image of Lebesgue measure on $(0,\infty)$ under $-h$. It is infinite and, by strict monotonicity of $w$, diffuse.

The tail of this image measure can be calculated for any continuous df with finite right endpoint, irrespective of the integrability of $h^2$. Indeed, $w(y)\le b-t$ if and only if $1-e^{-y}\le F(b-t)$. Equality $w(y)=b-t$ holds for at most one $y$, so
\[
 \nu_F((-\infty,-t))=\int_0^\infty\ind_{\{h(y)>t\}}\dd y=-\log(1-F(b-t)),\qquad t>0 ,
\]
which proves \eqref{eq:tail}.

Conversely, fix $b\in\R$ and $s>0$, and let $\nu$ be any L\'evy measure as in (iii). Its tail $T(t)=\nu((-\infty,-t))$ is continuous and nonincreasing, with limits infinity at zero and zero at infinity. Hence $F(b-st)=1-e^{-T(t)}$, $t>0$, extended by one on $[b,\infty)$, defines a continuous df with right endpoint $b$. By the preceding calculation the image under $-h/s$ is $\nu$. Thus $\int_0^\infty(1\wedge(h(y)/s)^2)\dd y<\infty$, which implies $\int_1^\infty h^2<\infty$ since $h$ is bounded on $[1,\infty)$. It follows that $Y/s$ has L\'evy measure $\nu$. A change of centre supplies any prescribed drift. In particular, taking $s=1$ gives the assertion about the range of laws up to location.

Finally, a law of the class in (iii) cannot be normal since it has no Gaussian part. It is also unbounded below. Indeed, splitting the integral in \eqref{eq:finite} at $y=1$ gives two characteristic exponents. Thus $Y$ has the law of a sum of two independent random variables, the first being $-\int_{(0,1]}h\dd N\le-h(1)N(1)$. Since $h(1)>0$ and $N(1)$ has unbounded support, this excludes the lognormal type. Consequently, if a limit in this class is attained, $a$ is bounded and, by convergence of types, the limit has the law of $Y/s$ up to location for some $s>0$. Uniqueness of the L\'evy triplet now gives $\nu((-\infty,-t))=\nu_F((-\infty,-st))$. In view of \eqref{eq:tail}, this proves necessity and completes the proof.
\end{proof}

\section*{Acknowledgements}
This work was partially funded by grant PID2023-150234NB-I00 of the Ministry of Science, Innovation and Universities of Spain. The authors belong to the research group Modelos Estoc\'asticos (E46\_23R), Gobierno de Arag\'on. M. Alcalde acknowledges doctoral scholarship ORDEN ECU/592/2024, Gobierno de Arag\'on.

OpenAI Codex assisted us in ensuring mathematical rigour, proofreading the manuscript and improving the exposition. We have reviewed and verified the manuscript and take full responsibility for its content.

\noindent The authors declare that they have no competing interests.

\end{document}